\documentclass[reqno]{amsproc}
\usepackage{xcolor}
\usepackage{amssymb}
\newtheorem{theorem}{Theorem}[section]

\usepackage{geometry}
 \usepackage{enumitem}
\theoremstyle{definition}
\newtheorem{definition}[theorem]{Definition}

\theoremstyle{remark}

\numberwithin{equation}{section}
\usepackage{epsfig} 
\usepackage{epstopdf} 
\begin{document}

\title[ Set-Valued Mixed Katugampola Integrals of Bivariate Functions ]{ A Note on Set-Valued Mixed Katugampola Integrals of Bivariate Functions and Their Properties}
%Selections of Set-Valued Katugampola Fractional Integral}



\author{Ria Talwar}
\address{Department of Mathematics, 
Punjab Engineering college
(Deemed to be University), 
Sector 12 Chandigarh 160012, India}
\email{riatalwarphd25maths@pec.edu.in}


\author{Rattan Lal*}
\address{Department of Mathematics, 
Punjab Engineering college
(Deemed to be University), 
Sector 12 Chandigarh 160012, India}
\email{rattanlal@pec.edu.in}

\author{Sucheta Dutt}
\address{Department of Mathematics, 
Punjab Engineering college
(Deemed to be University), 
Sector 12 Chandigarh 160012, India}
\email{sucheta@pec.edu.in}

%\thanks{The author.}

%    General info
%    General info
\date{January 1, 1994 and, in revised form, June 22, 1994.}

% \dedicatory{This paper is dedicated to our advisors.}

\thanks{$^*$Corresponding author: Rattan Lal, rattanlal@pec.edu.in }

\maketitle

\section{Abstract}
In this paper, we studied  the set-valued mixed Katugampola fractional integral for bivariate set-valued mappings defined on a rectangular domain in $\mathbb{R}^2$. We introduced the corresponding integral and investigate its fundamental properties. In particular, we established the results concerning boundedness, convexity, compactness and continuity with respect to the Hausdorff metric. Further, we examined the preservation of bounded variation and Lipschitz continuity under suitable conditions. Additionally, we proved the existence of continuous and Lipschitz selections of the resulting set-valued integral.

\section{Introduction}
The idea of fractal geometry was developed through the study of structures that exhibit irregularity and complexity beyond the scope of classical Euclidean geometry. In 1975, Mandelbrot, B.B. coined the term “fractal" and defined it as a set whose Hausdorff dimension strictly exceeds its topological dimension. This definition laid an important foundation for the subject \cite{Mandelbrot}. However, later it was considered to be too restrictive as this definition excluded certain sets that possess the characteristics of a fractal but do not satisfy this dimensional condition. As a result, fractal geometry is now studied through an understanding of structural properties of such sets rather than a single universally accepted definition. %A set $S$ is called a fractal if it has a fine structure, exhibits some form of self-similarity and is too irregular to be described using traditional geometry. 
Some examples of fractal include the Cantor Set, Von-Koch Curve and Sierpiński triangle. Fractal geometry finds applications in encoding images, iterations of complex functions, fluid dynamics, finance, etc \cite{Falconer}. For detailed work on fractals and their dimensions, one can go through \cite{Chandramouli2025,Liang2024,Liang2017,Selmi2025,Verma2024,Verma2023,Verma2022,VermaViswanathan2020,Yu2026}.

Fractional calculus is a generalization of the conventional concepts of differentiation and integration to fractional orders and has become an important aspect in both pure and applied analysis. Reimann-Liouville Integral and Hadamard fractional integral operators have been studied along with their properties and applications \cite{Kilbas,Podlubny}. Further, in 2011 Katugampola, U.N. introduced a generalized fractional integral from which Reimann-Liouville and Hadamard integrals can be obtained \cite{Katugampola2011}. Corresponding to these operators, a new fractional derivative was also presented by Katugampola, U.N. in 2014 that generalizes Reimann-Liouville and Hadamard fractional derivatives \cite{Katugampola2014}. In 2018 Verma, S. and Viswanathan, P. presented an analytic and geometric study of Katugampola fractional integral operator \cite{VermaViswanathan2018}. 

In usual setting of mathematical analysis, a function assigns a single value to each point of its domain. Set valued maps are an extension of these single valued maps, in the sense that a single point in the domain corresponds to more than one admissible value. Such maps are also called multi valued mappings. Aubin, J.P. and Frankowska, H. discussed the concept of set valued maps extensively in the year 2008 \cite{Aubin,Aubin2}. %In 2021 Pandey, M. et al. introduced the concept of $\gamma$-fractal function and fractal approximation for set-valued continuous map defined on closed and bounded intervals of real numbers is introduced and some properties of such fractal functions are studied  \cite{Pandey}. 
Further, in 2025 Agrawal, E. and Verma, S. constructed  $\gamma$-fractal surface corresponding to a continuous compact set-valued function using an iterated function system. The fractal function so obtained exhibits self-similarity and the condition for that fractal function to be Hölder continuous is derived \cite{Agrawal}, Again, in 2025 Kaur, P. et al. constructed set-valued fractal surfaces for countable data sets \cite{Kaur2025(2)}. These surfaces are approximated and error bounds between them are calculated. Moreover, Kaur, P. et al. constructed fractal functions for countable data sets in 2025 and these functions are used in approximations and the study of set-valued mappings. Some effective bounds on these functions are also obtained \cite{Kaur2025(1)}. 

Integration of set valued maps is one of the most fundamental parts of set valued analysis. A classical approach to this problem was given by Aumann, R.J. in 1965, who used integrable selections to define the integral of set valued mapping \cite{Aumann}. Since this approach links a set valued integral with the well known theory of ordinary integration, it is useful. Further developments have led to different notions of integrals and to the study of measurable selections, compactness and regularity properties of the resulting set valued mappings which was conducted by Hiai, F. and Umegaki, H. in 1977 \cite{HiaiUmegaki}. In 2000, Belov, S.A. and Chistyakov, V.V. gave a selection principle that guarantees the existence of a regular selection which is also a function of bounded variation \cite{Belov}. In 2025, Chandra, S. and Abbas, S. extended the Reimann-Liouville integral to the set valued Reimann-Liouville integral which is mapped to sets rather than single points \cite{ChandraAbbas2025}. Further, in 2025, Agrawal, E. and Verma, S. studied the composition of the fractal operator corresponding to the bivariate fractal interpolation and the mixed Reimann-Liouville fractional integral operator and vice-versa \cite{Agrawal2}. 

In the year 2021 Verma, S. and Viswanathan, P. presented the mixed Katugampola integral applicable to bivariate functions and investigated the fractal dimensions of graph of mixed Katugampola fractional integral corresponding to a continuous bivariate function of bounded variation in Arzela's sense on the rectangle $[a,b]\times[c,d]$ \cite{VermaViswanathan2021}. %Again, in 2021 Pandey, M. et al. estimated the fractal dimension associated with the graph of Katugampola fractional integral of a vector-valued  continuous function of bounded variation defined on a closed interval on $\mathbb{R}$ \cite{Pandey2021}. 
In 2022, Chandra, S. and Abbas, S. presented the study of box dimension of mixed Katugampola fractional integral corresponding to two-dimensional continuous functions on $[0,1]\times[0,1]$  \cite{ChandraAbbas2022}. In 2025, Yu, B. et al. investigated the graphs of continuous functions and their Katugampola fractional integral \cite{YuSelmi}. A further development includes the study of Katugampola fractional integral corresponding to the set-valued mappings which has been achieved by Kaur, P. et al. in 2026 \cite{Kaur2026}. For more insights related to Katugampola, one can refer to \cite{PengYao2019,YuSelmi2026}.

This paper deals with the study of set-valued Katugampola fractional integral for a  bivariate setting. Set-valued mixed Katugampola fractional integral is defined on a rectangular domain in $\mathbb{R}^2$ from the corresponding set-valued mapping. In Section 3, we have provided the preliminary knowledge that forms the basis of this paper. In Section 4, we have established  some fundamental properties of the set-valued mixed Katugampola fractional integral which include boundedness, convexity, compactness and continuity. In Section 5, it is shown that the set-valued mixed Katugampola fractional integral preserves bounded variation and Lipschitz continuity subject to certain conditions. In Section 6, we have shown the existence of continuous and Lipschitz selection. In Section 7, we have provided two potential problems that may be explored in future research.

\section{Preliminaries} \label{Sec2}
In this section, we present the preliminaries and the results which are used in the paper. Throughout the paper, $\Omega$ represents the rectangular domain  $[a,b]\times[c,d]$ which is a subset of the $\mathbb{R}^2$ such that $0\leq a<b$ and $0\leq c<d.$ $\mathfrak{I}$ denotes the collection of all integrable selections of the set-valued mapping $F$ and $L^1(\Omega)$ denotes the collection of all Lebesgue integrable functions over $\Omega.$

\begin{definition}
    Let $(X,d)$ be a metric space and $A$ be any non-empty subset of $X.$ Then distance of a point $x\in X$ from the set $A$ is defined as the infimum of distances of $x$ from all the points of $A,$ that is, 
    \begin{equation*}
 d(x,A)=\inf_{a\in A}d(x,a)
    \end{equation*}
\end{definition}

\begin{definition} \cite{Falconer}
   Consider two metric spaces $(X,d)$ and $(Y,d)$ with associated metric $d.$  Let $C$ and $D$ denote two non-empty, compact subsets of $X$ and $Y$ respectively. Then, the Hausdorff distance between $C$ and $D$, $d_H(C,D)$ is defined as follows:
    \[ d_H(C,D) =  \max\big\{\sup_{y\in D} d(y,C),\sup_{x\in C} d(x,D) \big \} \] 
    where $d(y,C)$ represents the distance of point $y$ from the set $C$ and $d(x,D)$ represents the distance of point $x$ from the set $D$.
\end{definition}

%\begin{definition}
 %   A set $S$ is called a convex set if for any two points $x_1,x_2\in S$ and any scalar
 % $\lambda\in [0,1]$, we have $\lambda x_1+(1-\lambda) x_2\in S.$
%\end{definition}

% \begin{definition}
%     Let $\Omega$ be a non-empty set. A collection $\mathcal{A}$ of subsets of $\Omega$ is a $\sigma$-algebra if it satisfies the following three conditions:
%     \begin{enumerate}
%         \item $\phi,\Omega\in \mathcal{A}$, where $\phi$ represents the empty set.
%         \item If a set $S\in \mathcal{A}$, then, its complement $\Omega\setminus S\in \mathcal{A}.$
%         \item If $S_1,S_2,S_3,...$ is a sequence of sets in $\mathcal{A}$, then their countable union $\bigcup_{n=1}^\infty S_n\in \mathcal{A}.$
%     \end{enumerate}
%     The smallest $\sigma$-algebra containing all the open sets of a topological space is known as Borel $\sigma$-algebra and the pair $(\Omega,\mathcal{A})$ is called a measurable space. The elements of $\mathcal{A}$ are called measurable sets.
% \end{definition}

\begin{definition}
    Consider a function $f:X\to Y$ between two measurable spaces $(X,\mathcal{A})$ and $(Y,\mathcal{B})$, where $\mathcal{A}$ and $\mathcal{B}$ are the Borel $\sigma$-algebras generated by open sets of $X$ and $Y.$ Then, $f$ is said to be Borel measurable if:
   \[f^{-1}(B)\in \mathcal{A} \text{ for every Borel set } B\in \mathcal{B}.\]
\end{definition}

\begin{definition}(The Dunford-Pettis Theorem) \cite{measuretheorybook} \label{DunfordPettis}
Let $\mu$ be a finite measure and let $\mathfrak{F}$ be some set of $\mu$-integrable functions. The set $\mathfrak{F}$ is uniformly integrable precisely when it has a compact closure in weak topology of $L^1(\mu).$ 
    \end{definition}

\begin{definition}
    A set-valued function $F$ from a set $X$ to a set $Y$, denoted as $F:X\rightrightarrows Y$, is defined as a function, $F:X\to \mathcal{P}(Y)$,  where $\mathcal{P}(Y)$ denote the power set of $Y.$ That is, every element $x\in X$ is associated to a subset of $Y.$
\end{definition}

\begin{definition} \cite{Aubin2}
   Let $F:X\rightrightarrows Y$ be a set-valued map. Let $t\in Dom(F).$ Then, $F$ is said to be upper semicontinuous at $t$ if for each neighbourhood $\mathcal{U}$ of $F(t),$ there exists $\delta 
   >0$ satisfying $F(t')\subset \mathcal{U}$ for all $t' \in B_X(t,\delta).$ If this condition holds true for every $t \in Dom(F)$, then $F$ is known to be an upper semicontinuous function. \\
   Let $\mathcal{U}$ be an open subset of $Y$ such that $\mathcal{U}\subset Y$ and $\mathcal{U} \cap F(t) \neq \phi.$ Then $F$ is said to be lower semicontinuous at $t$ if there exists $\delta>0$ such that $F(t') \cap \mathcal{U} \neq \phi$ for every $t'\in B_X(t,\delta).$ If this condition holds true for every $t \in Dom(F)$, then $F$ is known to be a lower semicontinuous function. \\
   A set-valued function, $F:X\rightrightarrows Y$ is said to be continuous if $F$ is both, upper semicontinuous and lower semicontinuous.
\end{definition}

\begin{definition}
Consider a measurable function  $f:\Omega \to \mathbb{R}$ such that $f \in L^1(\Omega).$ Then, $f$ is said to be a selection of the set-valued mapping $F$ if $f(x,y) \in F(x,y) $ for a.e. $(x,y)\in \Omega$.
\end{definition}

\begin{definition} (Measurable Selection Theorem) \cite{Aubin2} (Theorem 8.1.3)
   Let $X$ be a complete metric space and let $(\Omega,\mathcal{A})$ denote a measurable space. Let $F:\Omega \rightrightarrows X$ be a measurable set-valued map which assumes non-empty and compact values. Then, there exists a measurable selection of $F.$
\end{definition}

 \begin{definition}
     Let $F:\Omega\rightrightarrows \mathbb{R}$ be a set-valued map which assumes compact values. Then, $F$ is known to be Lipschitz with respect to $d_H$ on $\Omega$ if there exists a constant $L_F>0$ satisfying
     \[ d_H(F(x_1,y_1),F(x_2,y_2)) \le L_F|(x_1,y_1)-(x_2,y_2)| \text{ for all } (x_1,y_1), (x_2,y_2) \in \Omega. \]
     The constant $L_F$ is referred to as the Lipschitz constant of $F.$ 
 \end{definition}   
   
    \begin{definition}
        Let $F:\Omega \rightrightarrows\mathbb{R}$ be a set-valued map. $F$ is said to be integrably bounded whenever an integrable function $m:\Omega\to \mathbb{R}$ can be found for which $|r|\le m(x,y)$ holds for every $(x,y)\in \Omega$ and $r\in F(x,y)$. 
    \end{definition}
 
% \begin{definition}
%     For any positive real number x, the gamma function of x is defined as follows:
%     \begin{equation*}
%         \Gamma(x)=\int_0^\infty e^{-t}t^{x-1}dt
%     \end{equation*}
% \end{definition}
\begin{definition} 
   Consider a set-valued function $F:\Omega\rightrightarrows \mathbb{R}$ such that $F(u,v)$ is compact for every $(u,v)\in \Omega$. Let $\mathcal{T}=\{(x_i,y_j) : i=0,1,2,...,n, j=0,1,2,...,n\}$ be a set of points with $a=x_0\le x_1\le x_2\le ...\le x_{n}=b$  and $c=y_0\le y_1\le y_2\le ...\le y_{n}=d$ where $n\in \mathbb{N}.$ The total variation of $ F$ is defined by:
    \[ V_{(a,c)}^{(b,d)}(F)=\sup_{\mathcal{T}} \sum_{i=0}^{n-1}d_H(F(x_{i+1},y_{i+1}),F(x_i,y_i)) \]
    where supremum is considered over all the partitions $\mathcal{T}$ of $\Omega.$ If $V_{(a,c)}^{(b,d)}(F)$ remains bounded for all such set of points, then $F$ is said to be of bounded variation in Arzela sense on $\Omega=[a,b]\times[c,d].$ 
\end{definition}
\begin{definition} \cite{Podlubny}
    Let $a,b\in \mathbb{R}$ be such that $a<b$. The Reimann-Liouville fractional integral of a function $f:[a,b]\rightrightarrows \mathbb{R}$ is given by:
    \begin{equation*}
        \begin{aligned}
             _{a}\mathfrak{D}^{\gamma}f(s)=\frac{1}{\Gamma(\gamma)}\int_a^{s}(s-x)^{\gamma-1}f(x)dx
        \end{aligned}
    \end{equation*} 
     where $\gamma>0;$  $\gamma\in\mathbb{R}.$ 
\end{definition}

\begin{definition} \cite{ChandraAbbas2025}
  Let $a,b\in \mathbb{R}$ be such that $a<b$. For a set-valued function $F:[a,b]\rightrightarrows \mathbb{R}$, let $\mathfrak{I}$ be the collection comprising of all the integrable selections of $F$. The Riemann-Liouville set-valued fractional integral of $F$ is expressed as:
    \begin{equation*}
        \begin{aligned}
            _{a}\mathfrak{D}^{\gamma}F(s)=\bigg\{\frac{1}{\Gamma(\gamma)}\int_a^{s} (s-x)^{\gamma-1}f(x)dx:f\in\mathfrak{I}\bigg\}
        \end{aligned}
    \end{equation*}
    where $\gamma>0;$  $\gamma\in\mathbb{R}.$ 
\end{definition}
\begin{definition} \cite{Katugampola2011}
     Let $a,b\in \mathbb{R}$ such that $a<b$. The Katugampola fractional integral of a function $f:[a,b] \rightrightarrows \mathbb{R}$ is defined as follows:
     \begin{equation*}
         \begin{aligned}
             _{a}^{u}\mathfrak{D}^{\gamma} f(s)= \frac{(u+1)^{1-\gamma}}{\Gamma(\gamma)}\int_a^{s}(s^{u+1}-x^{u+1})^{\gamma-1}x^{u}f(x)dx
         \end{aligned}
     \end{equation*}
     where $\gamma>0$; $\gamma\in\mathbb{R}$; $u\neq -1.$
\end{definition}
 \begin{definition} \cite{VermaViswanathan2021} \label{bivariatekatu}
        The mixed Katugampola fractional integral of a function  $f:\Omega \to \mathbb{R}$ is given by: 
        \begin{equation*}
            \begin{aligned}
        _{(a,c)}^{(u,v)}\mathfrak{D}^{(\gamma,\rho)} f(s,t)= \frac{(u+1)^{1-\gamma}(v+1)^{1-\rho}}{\Gamma(\gamma)\Gamma(\rho)}\int_a^{s}\int_c^{t}(s^{u+1}-x^{u+1})^{\gamma-1}(t^{v+1}-y^{v+1})^{\rho-1}x^{u}y^{v}f(x,y)dydx
    \end{aligned}
        \end{equation*}
        where $\gamma>0,\rho>0$; $\gamma,\rho\in\mathbb{R}$ ; $u,v \neq -1$ are real numbers. 
    \end{definition}
 \begin{definition} \cite{Kaur2026} \label{setvaluedkatu}
     Let $a,b\in \mathbb{R}$ such that $a<b$. For a set-valued function $F:[a,b]\rightrightarrows \mathbb{R}$, let $\mathfrak{I}$ be the collection comprising of all the integrable selections of $F$. The Katugampola set-valued fractional integral of $F$ is expressed as:
     \begin{equation*}
         \begin{aligned}
             _{a}^{u}\mathfrak{D}^{\gamma} F(s)=\bigg\{\frac{(u+1)^{1-\gamma}}{\Gamma(\gamma)}\int_a^{s}(s^{u+1}-x^{u+1})^{\gamma-1}x^{u}f(x)dx : f\in\mathfrak{I}\bigg\}
         \end{aligned}
     \end{equation*}
      where $\gamma>0$; $\gamma\in\mathbb{R}$; $u\neq -1.$
 \end{definition}
   
    By combining \ref{bivariatekatu} and \ref{setvaluedkatu}, we define the set-valued Katugampola fractional integral corresponding to a bivariate function, i.e., the set-valued mixed Katugampola fractional integral, as follows:
\begin{definition} \label{K1}
Let $F:\Omega\rightrightarrows \mathbb{R}$ be a set-valued function and $\mathfrak{I}$ denote the collection of all integrable selections of $F.$ Then, we define set-valued left hand sided mixed Katugampola fractional integral as follows: 
\begin{equation*}
    \begin{aligned}
        _{(a,c)}^{(u,v)}\mathfrak{D}^{(\gamma,\rho)} F(s,t)=\bigg\{\frac{(u+1)^{1-\gamma}(v+1)^{1-\rho}}{\Gamma(\gamma)\Gamma(\rho)}\int_a^{s}\int_c^{t}(s^{u+1}-x^{u+1})^{\gamma-1}(t^{v+1}-y^{v+1})^{\rho-1}x^{u}y^{v}f(x,y)dydx : f\in\mathfrak{I}\bigg\}
    \end{aligned}
\end{equation*}
where $\gamma>0, \rho>0$; $\gamma,\rho\in\mathbb{R}$ ; $u,v \neq -1$ are real numbers.
\end{definition}
%\begin{definition}
%    Let $F$ be defined on a rectangular region $[a,b]\times[c,d]$. The mised Katugampola fractional integral of $F$ is defined as 
%    \begin{equation*}
 %       \begin{aligned}
  %         _{a,c}^{\rho,\sigma} \mathfrak{D}^{\nu,\mu}F(t)=\bigg\{ \frac{(\rho+1)^{1-\nu}(\sigma+1)^{1-\mu}}{\Gamma(\nu)\Gamma(\mu)}\int_a^t \int_c^s(t^{\rho+1}-s^{\rho+1})^{\nu-1}(s^{\sigma+1}-t^{\sigma+1})^{\mu-1}s^{\rho}t^{\sigma}f(s,t)dsdt,\\ ~~f(s,t) \in \mathfrak{I}\bigg\}
   %     \end{aligned}
    %\end{equation*}
    %where $\nu,\mu>0$ and $(\rho,\sigma)\neq (-1,-1).$
%S\end{definition}

\section{Some Basic Properties of the Set-Valued Mixed Katugampola Integral} \label{sec3}
\begin{theorem} \label{bounded}
Let $\Omega=[a,b]\times[c,d]$ such that $0 \leq a<b$ and $0\leq c< d$ be a subset of $\mathbb{R}^2.$ Consider $F:\Omega\rightrightarrows\mathbb{R}$ to be a set-valued function such that $F(s,t)$ takes non-empty, convex and compact values for every $(s,t)\in \Omega.$
Given that $F$ possesses Borel measurability and integrable boundedness, the set-valued mixed Katugampola integral is non-empty and bounded on $\Omega.$
\end{theorem}
 \begin{proof}
    First, we claim that $_{(a,c)}^{(u,n)}\mathfrak{D}^{(\gamma,\rho)} F(s,t)$ is a non-empty set. As a consequence of non-emptiness and closeness of $F$, it assumes a Borel-measurable value. Using measurable selection theorem, we get a Lebesgue measurable function $f:\Omega\to \mathbb{R}$ such that \[ f(s,t)\in F(s,t) \text{ for a.e. } (s,t)\in \Omega.\] 
   Additionally, as $F$ is integrably bounded, $|(m,n)|\le g(s,t)$ for all $(m,n)\in F(s,t)$ where $g:\Omega \to \mathbb{R}$ represents an integrable function. Consequently, each measurable selection belongs to the class of integrable functions. Hence, the integral \[ \int_a^{s}\int_c^{t}(s^{u+1}-x^{u+1})^{\gamma-1}(t^{v+1}-y^{v+1})^{\rho-1}x^{u}y^vf(x,y)dydx\] is well defined. Consider the following integral: \[ \frac{(u+1)^{1-\gamma}(v+1)^{1-\rho}}{\Gamma(\gamma)\Gamma(\rho)}\int_a^{s}\int_c^{t}(s^{u+1}-x^{u+1})^{\gamma-1}(t^{v+1}-y^{v+1})^{\rho-1}x^{u}y^vf(x,y)dydx.\] This integral lies in the set $_{(a,c)}^{(u,v)}\mathfrak{D}^{(\gamma,\rho)} F(s,t).$ Therefore,  $_{(a,c)}^{(u,v)}\mathfrak{D}^{(\gamma,\rho)} F(s,t)$ is a non-empty set. So, our claim is well established. \\ Further, we prove the boundedness of  $_{(a,c)}^{(u,v)}\mathfrak{D}^{(\gamma,\rho)} F(s,t)$. %$F$, being bounded on $\Omega$ satisfies  \\  $\sup_{(s,t)\in \Omega}d_H(F(s,t),\{(0,0)\})<\infty.$ 
   Now,  
    \begin{equation*}
        \begin{aligned}
     d_H(F(s,t),\{(0,0)\})=\max\bigg\{ \sup_{(m,n)\in F(s,t)}|(m,n)|,\inf_{(m,n) \in F(s,t) }|(m,n)|\bigg\}=\sup_{(m,n) \in F(s,t)}|(m,n)|.
        \end{aligned}
    \end{equation*}
    $F$, being bounded on $\Omega$ satisfies \[ \\  \sup_{(s,t)\in \Omega}d_H(F(s,t),\{(0,0)\})<\infty. \]
   Therefore, \[  \sup_{(s,t)\in \Omega}\sup_{(m,n) \in F(s,t) }|(m,n)| < \infty.\]
   Let  $\sup_{(s,t)\in \Omega}\sup_{(m,n) \in F(s,t) }|(m,n)|=M$
    \begin{equation*}
        \begin{aligned}
          d_H(_{(a,c)}^{(u,v)}\mathfrak{D}&^{(\gamma,\rho)} F(s,t),\{(0,0)\})=\sup_{ (x,t) \in _{(a,c)}^{(u,v)}\mathfrak{D}^{(\gamma,\rho)} F(s,t)} |(x,t)|\\
            =& \sup_{f \in \mathfrak{I}}\Bigg|\frac{(u+1)^{1-\gamma}(v+1)^{1-\rho}}{\Gamma(\gamma)\Gamma(\rho)}\int_a^{s}\int_c^{t}(s^{u+1}-x^{v+1})^{\gamma-1}(t^{v+1}-y^{v+1})^{\rho-1}x^{u}y^vf(x,y)dydx\Bigg|\\ 
            \le&  \frac{(u+1)^{1-\gamma}(v+1)^{1-\rho}}{\Gamma(\gamma)\Gamma(\rho)} \sup_{f \in \mathfrak{I}}\int_a^{s}\int_c^{t} |s^{u+1}-x^{u+1}|^{\gamma-1} |(t^{v+1}-y^{v+1})^{\rho-1}|x^u||y^v||f(x,y)|dydx 
              \end{aligned}
    \end{equation*}
    To find the bound, we have 
    \begin{equation*}
        \begin{aligned}
            \sup_{(s,t) \in \Omega}& d_H(_{(a,c)}^{(u,v)}\mathfrak{D}^{(\gamma,\rho)} F(s,t),\{(0,0)\})\\&\le\frac{(u+1)^{1-\gamma}(v+1)^{1-\rho}}{\Gamma(\gamma)\Gamma(\rho)}  \sup_{(s,t)\in \Omega}\sup_{f \in \mathfrak{I}}\int_a^{s}\int_c^{t} (|s^{u+1}-x^{u+1}|)^{\gamma-1} |(t^{v+1}-y^{v+1})^{\rho-1}|x^u||y^v||f(x,y)|dydx\\& \le M\frac{(u+1)^{1-\gamma}(v+1)^{1-\rho}}{\Gamma(\gamma)\Gamma(\rho)}\int_a^{s} |s^{u+1}-x^{u+1}|^{\gamma-1}|x|^{u}ds\int_c^{t}|t^{v+1}-y^{v+1}|^{\rho-1}|y|^vdy\\
            &= M\frac{(u+1)^{1-\gamma}(v+1)^{1-\rho}}{\gamma\Gamma(\gamma)\rho\Gamma(\rho)}(s^{u+1}-x^{u+1})^{\gamma}\Big|_a^{s}.(t^{v+1}-y^{v+1})^{\rho}\Big|_c^t\\
            &= M\frac{(u+1)^{1-\gamma}(v+1)^{1-\rho}}{\Gamma(\gamma+1)\Gamma(\rho+1)}(s^{u+1}-a^{u+1})^{\gamma}(t^{v+1}-c^{v+1})^{\rho}
        \end{aligned}
    \end{equation*}
    So, we arrive at the conclusion that \[\sup_{(s,t) \in \Omega} d_H( _{(a,c)}^{(u,v)}\mathfrak{D}^{(\gamma,\rho)} F(s,t),\{(0,0)\})\le  M\frac{(u+1)^{1-\gamma}(v+1)^{1-\rho}}{\Gamma(\gamma+1)\Gamma(\rho+1)}(b^{u+1}-a^{u+1})^{\gamma}(d^{v+1}-c^{v+1})^{\rho}.\] 
     Hence, the set-valued mixed Katugampola set valued integral is bounded.
 \end{proof}

 \begin{theorem} \label{convex}
     Consider a set-valued map $F:\Omega\to\mathbb{R}$ which is convex for every $(s,t)\in \Omega$. Then, the set-valued mixed Katugampola fractional integral corresponding to F preserves convexity for every $\gamma,\rho > 0$ and $ u,v\neq -1,$  that is, $_{(a,c)}^{(u,v)}\mathfrak{D}^{(\gamma,\rho)} F(s,t)$ forms a convex set for every $(s,t)\in \Omega.$
 \end{theorem}
 \begin{proof}
 Let $(s,t) \in \Omega.$ If $_{(a,c)}^{(u,v)}\mathfrak{D}^{(\gamma,\rho)} F(s,t)$ is empty or contains exactly one element, then the result follows trivially. If not, then for any $ m_1, m_2 \in _{(a,c)}^{(u,v)}\mathfrak{D}^{(\gamma,\rho)} F(s,t),$ then there exist integrable selections $f_1,f_2$ such that 
 \[ m_i=\frac{(u+1)^{1-\gamma}(v+1)^{1-\rho}}{\Gamma(\gamma)\Gamma(\rho)}\int_a^{s}\int_c^{t}(s^{u+1}-x^{u+1})^{\gamma-1}(t^{v+1}-y^{v+1})x^uy^vf_i(x,y)dydx,~~i=1,2.\] 
 For any $ \lambda \in [0,1],$ we have the convex combination of $m_1$ and $m_2$ as follows: 
 \begin{equation} \label{equation1}
     \begin{aligned}
  \lambda m_1&+(1-\lambda)m_2\\=&\lambda\frac{(u+1)^{1-\gamma}(v+1)^{1-\rho}}{\Gamma(\gamma)\Gamma(\rho)}\int_a^{s}\int_c^{t}(s^{u+1}-x^{u+1})^{\gamma-1}(t^{v+1}-y^{v+1})^{\rho-1}x^uy^vf_1(x,y)dydx\\& \hspace{1cm}+(1-\lambda)\frac{(u+1)^{1-\gamma}(v+1)^{1-\rho}}{\Gamma(\gamma)\Gamma(\rho)}\int_a^{s}\int_c^{t}(s^{u+1}-x^{u+1})^{\gamma-1}(t^{v+1}-y^{v+1})^{\rho-1}x^uy^vf_2(x,y)dydx.
  \end{aligned}
  \end{equation}
  Using the linearity property of Lebesgue integral in right hand side of equation (\ref{equation1}),
  \begin{equation*}
      \begin{aligned}
  \lambda m_1&+(1-\lambda)m_2\\&=\frac{(u+1)^{1-\gamma}(v+1)^{1-\rho}}{\Gamma(\gamma)\Gamma(\rho)}\int_a^{s}\int_c^{t}(s^{u+1}-x^{u+1})^{\gamma-1}(t^{v+1}-y^{v+1})^{\rho-1}x^uy^v(\lambda f_1(x,y)+(1-\lambda) f_2(x,y))dydx .
  \end{aligned}
 \end{equation*}
Since $f_1$ and $f_2$ are the integrable selections of $ F,$ this implies $f_1(s,t)\in F(s,t)$ and $f_2(s,t)\in F(s,t).$ Now, $F(s,t)$ is a convex set for each $(s,t)\in \Omega.$ This implies  $\lambda f_1(s,t)+(1-\lambda)f_2(s,t)\in F(s,t).$ As a result, $\lambda f_1(s,t)+(1-\lambda)f_2(s,t)$ is also an integrable selection of $F(s,t).$ Let $\lambda f_1(s,t)+(1-\lambda)f_2(s,t)=f(s,t).$ Using this substitution in the above equation, we get
 \begin{equation} \label{equation2}
     \begin{aligned}
    \lambda m_1+(1-\lambda)m_2=\frac{(u+1)^{1-\gamma}(v+1)^{1-\rho}}{\Gamma(\gamma)\Gamma(\rho)}\int_a^{s}\int_c^{t}(s^{u+1}-x^{u+1})^{\gamma-1}(t^{v+1}-y^{v+1})^{\rho-1}x^uy^vf(x,y)dydx.
     \end{aligned}
 \end{equation}
 Now, the right hand side of equation (\ref{equation2}) belongs to $_{(a,c)}^{(u,v)}\mathfrak{D}^{(\gamma,\rho)} F(s,t)$. Therefore, we conclude that $ \lambda m_1+(1-\lambda)m_2\in _{(a,c)}^{(u,v)}\mathfrak{D}^{(\gamma,\rho)} F(s,t). $
 Thus, every convex combination of elements belonging to  $_{(a,c)}^{(u,v)}\mathfrak{D}^{(\gamma,\rho)}F(s,t)$ remains in this set itself. This proves the convexity of  $_{(a,c)}^{(u,v)}\mathfrak{D}^{(\gamma,\rho)}F(s,t)$.
 \end{proof}
 \begin{theorem} \label{compact}
    Consider a set-valued map $F:\Omega \rightrightarrows \mathbb{R}$ which assumes non-empty, compact values. Under the assumption that $F$ is Borel measurable and integrably bounded on $\Omega$, the set-valued mixed Katugampola integral,  $_{(a,c)}^{(u,v)}\mathfrak{D}^{(\gamma,\rho)}F(s,t)$ is compact  for every $(s,t)\in \Omega$. % and the mapping  to $_{(a,c)}^{(p,q)}\mathfrak{D}^{(\gamma,\rho)}F(s,t)$ preserves the continuity on $\Omega$, for $p,q \neq -1, \gamma,\rho >0,$ in the Hausdorff metric $d_H$. 
\end{theorem}
\begin{proof}
     Since the conditions of Theorem \ref{bounded} are satisfied by $F$ for every $(s,t)\in \Omega,$ the set $_{(a,c)}^{(u,v)}\mathfrak{D}^{(\gamma,\rho)}F(s,t)$ is non-empty. Let $\mathfrak{I}$ denote the set of all integrable selections of $F$. Integrable boundedness of $F$ suggests that there exists $u_1:\Omega\to \mathbb{R}$ satisfying $\sup\{ |\mathfrak{s}|:\mathfrak{s}\in F(s,t)\}\le u_1(s,t)$ for a.e. $(s,t)\in \Omega.$ So, if $f$ is any integrable selection, we get $|f(s,t)|\le u_1(s,t)$ for a.e. $(s,t) \in \Omega.$ From Definition \ref{K1} the set-valued mixed Katugampola integral is given by
     \begin{equation*}
    \begin{aligned}
        _{(a,c)}^{(u,v)}\mathfrak{D}&^{(\gamma,\rho)}F(s,t)\\&=\bigg\{\frac{(u+1)^{1-\gamma}(v+1)^{1-\rho}}{\Gamma(\gamma)\Gamma(\rho)}\int_a^{s}\int_c^{t}(s^{u+1}-x^{u+1})^{\gamma-1}(t^{v+1}-y^{v+1})^{\rho-1}x^uy^vf(x,y)dydx:f\in\mathfrak{I}\bigg\}.
    \end{aligned}
\end{equation*}
For any $(x,y)\in \Omega$ we have 
\begin{equation*}
    \begin{aligned}
      \Bigg|  &\frac{(u+1)^{1-\gamma}(v+1)^{1-\rho}}{\Gamma(\gamma)\Gamma(\rho)}\int_a^{s}\int_c^{t}(s^{u+1}-x^{u+1})^{\gamma-1}(t^{v+1}-y^{v+1})x^uy^vf(x,y)dydx \Bigg| \\&\le \frac{(u+1)^{1-\gamma}(v+1)^{1-\rho}}{\Gamma(\gamma)\Gamma(\rho)}\int_a^{s}\int_c^{t}(s^{u+1}-x^{u+1})^{\gamma-1}(t^{v+1}-y^{v+1})^{\rho-1}x^uy^v|f(x,y)|dydx \\ &\le \frac{(u+1)^{1-\gamma}(v+1)^{1-\rho}}{\Gamma(\gamma)\Gamma(\rho)}\int_a^{s}\int_c^{t}(s^{u+1}-x^{u+1})^{\gamma-1}(t^{v+1}-y^{v+1})^{\rho-1}x^uy^v u_1(x,y)dydx
    \end{aligned}
\end{equation*}
Since $\gamma,\rho>0$ and $u,v\neq-1$ and $u_1 \in L^1(\Omega),$ there exists $K>0$ which bounds $f$ for all $(s,t) \in \Omega$, for every $f\in \mathfrak{I}.$ Thus, $_{(a,c)}^{(u,v)}\mathfrak{D}^{(\gamma,\rho)}F(s,t)$ is bounded for every $(s,t)\in \Omega.$\\ Now, we examine the closure of  $_{(a,c)}^{(u,v)}\mathfrak{D}^{(\gamma,\rho)}F(s,t).$ Consider a sequence $\{x_N\} \in _{(a,c)}^{(u,v)}\mathfrak{D}^{(\gamma,\rho)}F(s,t)$ converging to some $x\in \mathbb{R}.$ Then we can get an integrable selection $f_N$ of $F$ such that 
\[ x_N= \frac{(u+1)^{1-\gamma}(v+1)^{1-\rho}}{\Gamma(\gamma)\Gamma(\rho)}\int_a^{s}\int_c^{t}(s^{u+1}-x^{u+1})^{\gamma-1}(t^{v+1}-y^{v+1})x^uy^vf_N(x,y)dydx. \] 
Since $F$ is integrably bounded, this implies that every $f_N$ is integrably bounded. That is, there exists $u_2:\Omega\to \mathbb{R}$ satisfying $|f_N(s,t)|\le u_2(s,t)$ for a.e. $(s,t)\in \Omega$ and $N\in \mathbb{N}.$ So, using Definition \ref{DunfordPettis}, we get a subsequence $g_{M}$ and a function  $g \in L^1$ such that $g_{M} \rightharpoonup g
\quad \text{weakly in } L^1 $ \cite{measuretheorybook}.

%Therefore, $f_n(t)$ has a convergent subsequence and let that sequence is $g_m(t)$ such that $g_m(t)\to %g(t)$ for a.e. $t\in \Omega$,  where $g(t)\in L^1(I).$ Since $g_n(t)\in F(t)$ and $F(t)$ is compact, we can %conclude that \[g(t) \in F(t) \text{ for a.e. } t\in \Omega. \] Hence, $g\in \mathfrak{I}$ that is, $g$ is %integrable selection of $F.$ By the $(t^{\rho+1}-s^{\rho+1})^{\nu-1}s^{\rho}\ge0$ and in $L^1([a,t]).$ %the Lebesgue's dominated convergence theorem give 
Therefore,
\begin{equation*}
    \begin{aligned}
 \int_a^{s}\int_c^{t}(s^{u+1}-x^{u+1})^{\gamma-1}(t^{v+1}-y^{v+1})x^uy^v&g_M(x,y)dxdy \to \\ &\int_a^{s}\int_c^{t}(s^{u+1}-x^{u+1})^{\gamma-1}(t^{v+1}-y^{v+1})x^uy^vg(x,y)dydx .
 \end{aligned}
 \end{equation*}
Multiplying by the scalar $ \frac{(u+1)^{1-\gamma}(v+1)^{1-\rho}}{\Gamma(\gamma)\Gamma(\rho)}$ on both sides, we get
\begin{equation*}
    \begin{aligned}
 \frac{(u+1)^{1-\gamma}(v+1)^{1-\rho}}{\Gamma(\gamma)\Gamma(\rho)}\int_a^{s}\int_c^{t}(s^{u+1}-x^{u+1})^{\gamma-1}(t^{v+1}-y^{v+1})^{\rho-1}x^uy^vg_M(x,y)dydx \to \\& \hspace{-9.5cm} \frac{(u+1)^{1-\gamma}(v+1)^{1-\rho}}{\Gamma(\gamma)\Gamma(\rho)}\int_a^{s}\int_c^{t}(s^{u+1}-x^{u+1})^{\gamma-1}(t^{v+1}-y^{v+1})^{\rho-1)}x^uy^vg(x,y)dydx.
  \end{aligned}
\end{equation*}
Let \[\frac{(u+1)^{1-\gamma}(v+1)^{1-\rho}}{\Gamma(\gamma)\Gamma(\rho)}\int_a^{s}\int_c^{t}(s^{u+1}-x^{u+1})^{\gamma-1}(t^{v+1}-y^{v+1})^{\rho-1)}x^uy^vg(x,y)dydx=\mathfrak{M}(s,t).\]
Now, $\mathfrak{M}(s,t) \in ~_{(a,c)}^{(u,v)}\mathfrak{D}^{(\gamma,\rho)} F(s,t)$ for every $(s,t)\in \Omega$. Therefore, $_{(a,c)}^{(u,v)}\mathfrak{D}^{(\gamma,\rho)} F(s,t)$ is closed. So, being bounded and closed, $_{(a,c)}^{(u,v)}\mathfrak{D}^{(\gamma,\rho)} F(s,t)$ is compact. % Now we show the continuity of $_{(a,c)}^{(p,q)}\mathfrak{D}^{(\gamma,\rho)} F(s,t).$ Let $(t_1,t_2),(r_1,r_2) \in \Omega$ and $f \in \mathfrak{I}.$ Then  
\end{proof}
 \begin{theorem} \label{continuity}
    Consider a set-valued map $F:\Omega \rightrightarrows \mathbb{R}$ whose range consists of non-empty and compact sets. In the case where $F$ is Borel measurable and integrably bounded on $\Omega,$ for every $(s,t)\in \Omega, ~~u,v \neq -1 \text{~~and~~} \gamma,\rho >0, $ the function $_{(a,c)}^{(u,v)}\mathfrak{D}^{(\gamma,\rho)}F(s,t)$ is continuous on $\Omega$ in the Hausdorff metric $d_H$. 
\end{theorem}
\begin{proof}
     Take any two elements, $(x_1,y_1),(x_2,y_2) \in \Omega$.
     As a result of Theorem \ref{bounded}, the set $_{(a,c)}^{(u,v)}\mathfrak{D}^{(\gamma,\rho)}F(s,t)$ is non-empty for each $(s,t)\in \Omega$. Let $f \in \mathfrak{I}$. Then, 
\begin{equation*}
    \begin{aligned}
&\frac{(u+1)^{1-\gamma}(v+1)^{1-\rho}}{\Gamma(\gamma)\Gamma(\rho)}\int_a^{x_1}\int_c^{y_1}(x_1^{u+1}-x^{u+1})^{\gamma-1}(y_1^{v+1}-y^{v+1})^{\rho-1}x^uy^vf(x,y)dydx\\&-\frac{(u+1)^{1-\gamma}(v+1)^{1-\rho}}{\Gamma(\gamma)\Gamma(\rho)}\int_a^{x_2}\int_c^{y_2}(x_2^{u+1}-x^{u+1})^{\gamma-1}(y_2^{v+1}-y^{v+1})^{\rho-1}x^uy^vf(x,y)dydx \\=&\frac{(u+1)^{1-\gamma}(v+1)^{1-\rho}}{\Gamma(\gamma)\Gamma(\rho)}\\&\bigg( \int_a^{x_2}\int_c^{y_2}\big((x_1^{u+1}-x^{u+1})^{\gamma-1}(y_1^{v+1}-y^{v+1})^{\rho-1}-(x_2^{u+1}-x^{u+1})^{\gamma-1}(y_2^{v+1}-y^{v+1})^{\rho-1})x^uy^vf(x,y)dydx \\ & + \int_{x_2}^{x_1}\int_{y_2}^{y_1}(x_1^{u+1}-x^{u+1})^{\gamma-1}(y_1^{v+1}-y^{v+1})^{\rho-1}x^uy^vf(x,y)dxdy\bigg)
   \end{aligned}
\end{equation*}
Taking the absolute value into account,
\begin{equation*}
    \begin{aligned}
        &\bigg|\frac{(u+1)^{1-\gamma}(v+1)^{1-\rho}}{\Gamma(\gamma)\Gamma(\rho)}\\&\bigg( \int_a^{x_2}\int_c^{y_2}\big((x_1^{u+1}-x^{u+1})^{\gamma-1}(y_1^{v+1}-y^{v+1})^{\rho-1}-(x_2^{u+1}-x^{u+1})^{\gamma-1}(y_2^{v+1}-y^{v+1})^{\rho-1}\big)x^uy^vf(x,y)dydx \\&+ \int_{x_2}^{x_1}\int_{y_2}^{y_1}(x_1^{u+1}-x^{u+1})^{\gamma-1}(y_1^{v+1}-y^{v+1})^{\rho-1}x^uy^vf(x,y)dydx\bigg)\bigg|\\&\le\frac{(u+1)^{1-\gamma}(v+1)^{1-\rho}}{\Gamma(\gamma)\Gamma(\rho)}\\&\bigg( \int_a^{x_2}\int_c^{y_2}\bigg|(x_1^{u+1}-x^{u+1})^{\gamma-1}(y_1^{v+1}-y^{v+1})^{\rho-1}-(x_2^{u+1}-x^{u+1})^{\gamma-1}(y_2^{v+1}-y^{v+1})^{\rho-1}\bigg|x^uy^v|f(x,y)|dydx\\&+\int_{x_2}^{x_1}\int_{y_2}^{y_1}\bigg|(x_1^{u+1}-x^{u+1})^{\gamma-1}(y_1^{v+1}-y^{v+1})^{\rho-1}\bigg|x^uy^v|f(x,y)|dydx\bigg)
    \end{aligned}
\end{equation*}
Let the expression on the right hand side of the above equation be denoted by $ Z((x_1,y_1),(x_2,y_2))$. We claim that $ Z((x_1,y_1),(x_2,y_2))\to 0$ as $(x_1,y_1)\to (x_2,y_2).$\\ Since $(x_2,y_2) \in \Omega,$ for a.e. $(s,t) \in [a,x_2)\times[c,y_2)$,
\[(x_1^{u+1}-x^{u+1})^{\gamma-1}(y_1^{v+1}-y^{v+1})^{\rho-1} \to (x_2^{u+1}-x^{u+1})^{\gamma-1}(_2^{v+1}-y^{v+1})^{\rho-1} \text{ as } (x_1,y_1)\to (x_2,y_2). \]
Now, since f is integrably bounded, i.e., $f(s,t)\leq u_1(s,t),$ we have, 
\begin{equation*}
    \begin{aligned}
 &\int_a^{x_2}\int_c^{y_2}\big|(x_1^{u+1}-x^{u+1})^{\gamma-1}(y_1^{v+1}-y^{v+1})^{\rho-1}-(x_2^{u+1}-x^{u+1})^{\gamma-1}(y_2^{v+1}-y^{v+1})^{\rho-1}\big|x^uy^v|f(x,y)|dydx \\ & \le \int_a^{x_2}\int_c^{y_2}\big|(x_1^{u+1}-x^{u+1})^{\gamma-1}(y_1^{v+1}-y^{v+1})^{\rho-1}-(x_2^{u+1}-x^{u+1})^{\gamma-1}(y_2^{v+1}-y^{v+1})^{\rho-1}\big|x^uy^v|u_1(x,y)|dydx.
  \end{aligned}
\end{equation*}
As $ \big((x_1^{u+1}-x^{u+1})^{\gamma-1}(y_1^{v+1}-y^{v+1})^{\rho-1}-(x_2^{u+1}-x^{u+1})^{\gamma-1}(y_2^{v+1}-y^{v+1})^{\rho-1}\big) \in L^1(\Omega)$, so, using Lebesgue's dominated convergence theorem 
\begin{equation*}
    \begin{aligned}
 \int_a^{x_2}\int_c^{y_2}\big|(x_1^{u+1}-x^{u+1})^{\gamma-1}(y_1^{v+1}-y^{v+1})^{\rho-1}-(x_2^{u+1}-x^{u+1})^{\gamma-1}(y_2^{v+1}-y^{v+1})^{\rho-1}\big|x^uy^v|u_1(x,y)|dydx \to 0\\
  \end{aligned}
\end{equation*}
as $(x_1,y_1)\to (x_2,y_2).$
Now, for the other part of the integral 
\begin{equation*}
    \begin{aligned}
       0\le \int_{x_2}^{x_1}\int_{y_2}^{y_1}\bigg|(x_1^{u+1}-&x^{u+1})^{\gamma-1}(y_1^{v+1}-y^{v+1})^{\rho-1}\bigg|x^uy^v|f(x,y)|dydx\\&\le \int_{x_2}^{x_1}\int_{y_2}^{y_1}\bigg|(x_1^{u+1}-x^{u+1})^{\gamma-1}(y_1^{v+1}-y^{v+1})^{\rho-1}\bigg|x^uy^v|u_1(x,y)|dydx \to 0\\
    \end{aligned}
\end{equation*}
as $(x_1,y_1)\to (x_2,y_2)$, because domain of integration collapses to a single point.  Consider any arbitrary point $m\in _{(a,c)}^{(u,v)}\mathfrak{D}^{(\gamma,\rho)}F(x_1,y_1),$ corresponding to which there exists some $f \in \mathfrak{I}$ such that
\begin{equation*}
    \begin{aligned}
m=\frac{(u+1)^{1-\gamma}(v+1)^{1-\rho}}{\Gamma(\gamma)\Gamma(\rho)}\int_a^{x_1}\int_c^{y_1}(x_1^{u+1}-x^{u+1})^{\gamma-1}(y_1^{v+1}-y^{v+1})^{\rho-1}x^uy^vf(x,y)dydx.
 \end{aligned}
\end{equation*}
Take $n\in _{(a,c)}^{(u,v)}\mathfrak{D}^{(\gamma,\rho)} F(x_2,y_2)$ such that the integral corresponding to $n$ is constructed for the same $f\in \mathfrak{I}$ as that considered for the point $m.$ That is,
\begin{equation*}
    \begin{aligned}
n=\frac{(u+1)^{1-\gamma}(v+1)^{1-\rho}}{\Gamma(\gamma)\Gamma(\rho)}\int_a^{x_2}\int_c^{y_2}(x_1^{u+1}-x^{u+1})^{\gamma-1}(y_1^{v+1}-y^{v+1})^{\rho-1}x^uy^vf(x,y)dydx.
\end{aligned}
\end{equation*}
Substituting this integrals as $m$ and $n$ in the above proved inequality, we get
\begin{equation*}
 |m-n| \le  Z((x_1,y_1),(x_2,y_2)),
 \end{equation*}
 which implies 
      \begin{equation*}
          \begin{aligned}
             \sup_{m\in  _{(a,c)}^{(u,v)}\mathfrak{D}^{(\gamma,\rho)} F(x_1,y_1)}~ \inf_{n\in _{(a,c)}^{(u,v)}\mathfrak{D}^{(\gamma,\rho)} F(x_2,y_2)}|m-n| \le  Z((x_1,y_1),(x_2,y_2)).
         \end{aligned}
      \end{equation*}
By the definition of Hausdorff metric, we get
\[ d_H\bigg({_{(a,c)}^{(u,v)}}\mathfrak{D}^{(\gamma,\rho)} F(x_1,y_1),_{(a,b)}^{(u,v)}\mathfrak{D}^{(\gamma,\rho)} F(x_2,y_2)\bigg) \le  Z((x_1,y_1),(x_2,y_2)) \] for every $(x_1,y_1),(x_2,y_2) \in \Omega.$ So, $ Z((x_1,y_1),(x_2,y_2))\to 0$ as $(x_1,y_1)\to (x_2,y_2).$ Consequently, the function $ _{(a,c)}^{(u,v)}\mathfrak{D}^{(\gamma,\rho)} F(x_1,y_1)$ is continuous on $\Omega$ with respect to the Hausdorff metric $d_H .$  
\end{proof}

\section{Bounded Variation and Lipschitz Continuity of the Set-Valued Mixed Katugampola Integral} \label{sec4}
 \begin{theorem} \label{BoundVar}
     Consider $F:\Omega \rightrightarrows \mathbb{R} $ as a set-valued map whose values are non-empty, compact, convex, Borel measurable and integrably bounded values on $\Omega.$ Additionally assume that $F$ has a bounded variation on $\Omega$ with respect to $d_H$ in Arzela sense and $u,v \neq -1, ~\gamma,\rho >1.$ Then, the set-valued mixed Katugampola integral $_{(a,c)}^{(u,v)}\mathfrak{D}^{(\gamma,\rho)} F(s,t)$ is non empty and convex for $(s,t)\in \Omega$, and $_{(a,c)}^{(u,v)}\mathfrak{D}^{(\gamma,\rho)} F(s,t)$  also has a bounded variation on $\Omega$ with respect to $d_H$ in Arzela sense.
 \end{theorem}
 \begin{proof}
     Since $F(s,t)$ is non-empty, compact, Borel-measurable and integrably bounded, by Theorem \ref{bounded} and Theorem \ref{compact}, the set $_{(a,c)}^{(u,v)}\mathfrak{D}^{(\gamma,\rho)} F(s,t)$ is non-empty, compact for every $(s,t)\in \Omega$ and using Theorem \ref{continuity}, the function $_{(a,c)}^{(u,v)}\mathfrak{D}^{(\gamma,\rho)} F(s,t)$ is continuous on $\Omega$ with respect to $d_H.$ Also, since $F(s,t)$ is convex, according to Theorem \ref{convex}, the set $_{(a,c)}^{(u,v)}\mathfrak{D}^{(\gamma,\rho)} F(s,t)$  is convex. Therefore, it is enough to prove that  $_{(a,c)}^{(u,v)}\mathfrak{D}^{(\gamma,\rho)} F(s,t)$  is function of bounded variation. 
     \\Now, for each $(s,t)\in \Omega,$ $F(s,t)$ is a non empty, compact and convex subset of $\mathbb{R}$, which forces $F(s,t)$ to be a closed interval. So, if $\underline{f}(s,t):= \inf F(s,t)  \text{ and } \overline{f}(s,t):=\sup F(s,t)$, then the set-valued function $F(s,t)$ can be written as $ F(s,t)= [\underline{f}(s,t),\overline{f}(s,t)] \text{ for all } (s,t)\in \Omega.$
   
    Consider a partition
    \begin{equation*}
      \begin{aligned}
  \Gamma_s=\{0\le a=s_1 <s_2 <s_3<\ldots < s_N=b \}\\ \text{and} ~\Gamma_t=\{0\le c=t_1 <t_2 <t_3<\ldots < t_N=d \}
  \end{aligned}
  \end{equation*}
  \\of $\Omega=[a,b]\times[c,d].$ Now, the Hausdorff distance is measured as
  \begin{equation*}
      \begin{aligned}
  d_H(F(s_i,t_i),F(s_{i-1},t_{i-1}))=& d_H([\underline{f}(s_i,t_i),\overline{f}(s_i,t_i)],[\underline{f}(s_{i-1},t_{i-1}),\overline{f}(s_{i-1},t_{i-1})])\\
  =&\max \big\{ |\underline{f}(s_i,t_i)-\underline{f}(s_{i-1},t_{i-1})|, |\overline{f}(s_{i},t_i)-\overline{f}(s_{i-1},t_{i-1})|\big\}.
   \end{aligned}
  \end{equation*}
  From this 
   \begin{equation*}
       \begin{aligned}
           \sum_{i=1}^{N}|\overline{f}(s_{i},t_i)-\overline{f}(s_{i-1},t_{i-1})|\le& \sum_{i=1}^N d_H(F(s_i,t_i),F(s_{i-1},t_{i-1}))  \text{ and, } \\
           \sum_{i=1}^{N}|\underline{f}(s_i,t_i)-\underline{f}(s_{i-1},t_{i-1})|\le& \sum_{i=1}^N d_H(F(s_i,t_i),F(s_{i-1},t_{i-1})).
       \end{aligned}
   \end{equation*}
 Taking supremum over all partitions, $\Gamma_s$ and $\Gamma_t$ we get
  \begin{equation*}
      \begin{aligned}
          V_{(a,c)}^{(b,d)}(\overline{f})\le V_{(a,c)}^{(b,d)}(F)< \infty  \text{ and }  V_{(a,c)}^{(b,d)}(\underline{f})\le V_{(a,c)}^{(b,d)}(F) < \infty
      \end{aligned}
  \end{equation*}
as $F$ is of bounded variation. Therefore, $\underline{f}$ and $ \overline{f}$ are the functions of bounded variation on $I$ in the sense of Arzela. Consequently, $\underline{f}$ and $ \overline{f}$  are bounded on $\Omega.$\\ For $(s,t)\in \Omega$, define 
\begin{equation*}
    \begin{aligned}
        (_{(a,c)}^{(u,v)}\mathfrak{D}^{(\gamma,\rho)} \underline{f})(s,t)=\frac{(u+1)^{1-\gamma}(v+1)^{1-\rho}}{\Gamma(\gamma)\Gamma(\rho)}\int_a^{s}\int_c^{t}(s^{u+1}-x^{u+1})^{\gamma-1}(t^{v+1}-y^{v+1})x^uy^v\underline{f}(x,y)dydx.
    \end{aligned}
\end{equation*}
Similarly, 
\begin{equation*}
    \begin{aligned}
        (_{(a,c)}^{(u,v)}\mathfrak{D}^{(\gamma,\rho)} \overline{f})(s,t)=\frac{(u+1)^{1-\gamma}(v+1)^{1-\rho}}{\Gamma(\gamma)\Gamma(\rho)}\int_a^{s}\int_c^{t}(s^{u+1}-x^{u+1})^{\gamma-1}(t^{v+1}-y^{v+1})x^uy^v\overline{f}(x,y)dydx.
    \end{aligned}
\end{equation*}
Since $\underline{f}$ and $\overline{f}$ are both bounded and integrable, both the operators $_{(a,c)}^{(u,v)}\mathfrak{D}^{(\gamma,\rho)} \underline{f}$ and $_{(a,c)}^{(u,v)}\mathfrak{D}^{(\gamma,\rho)} \overline{f}$ are well defined. Now, we claim that both these operators are Lipschitz and hence, are functions of bounded variation on $\Omega$. Since $\underline{f}$ is bounded, we get a real number $M>0$ which satisfies $\underline{f}(s,t)\le M$ for all $(s,t)\in \Omega. $ Also, for all $(s,t) \in (a,b]\times(c,d]$, partial derivative of $_{(a,c)}^{(u,v)}\mathfrak{D}^{(\gamma,\rho)}\underline{f}(s,t)$ can be found as $\frac{\partial}{\partial s} \bigg(_{(a,c)}^{(u,v)}\mathfrak{D}^{(\gamma,\rho)}\underline{f}(s,t)\bigg)$ and $\frac{\partial}{\partial t} \bigg(_{(a,c)}^{(u,v)}\mathfrak{D}^{(\gamma,\rho)}\underline{f}(s,t)\bigg).$
\\Let 
\begin{equation*}
\begin{aligned}
\int_a^{s}\int_c^{t}(s^{u+1}-x^{u+1})^{\gamma-1}(t^{v+1}-y^{v+1})x^uy^v\underline{f}(x,y)dydx=I(x,y)
\end{aligned}
\end{equation*}
and let 
\begin{equation*}
\begin{aligned}
\int_c^{t}(s^{u+1}-x^{u+1})^{\gamma-1}(t^{v+1}-y^{v+1})x^uy^v\underline{f}(x,y)dydx=J(x,y).
\end{aligned}
\end{equation*}
So, we have $I(x,y)=\int_a^{s}J(x,y)dx$.
%\begin{equation*}
   % \begin{aligned}
   %     (_a^\rho\mathfrak{D}^\nu)' \underline{f}(t)=\frac{(\rho+1)^{2-\nu}(\nu-1)}{\Gamma(\nu)}\int_a^tt^\rho(t^{\rho+1}-s^{\rho+1})^{\nu-2}s^{\rho}\underline{f}(s)ds.
%    \end{aligned}
%\end{equation*}
%Hence, 
%\begin{equation*}
    %\begin{aligned}
   %     |(_a^\rho\mathfrak{D}^\nu)' \underline{f}(t)|&=\frac{(\rho+1)^{2-\nu}(\nu-1)}{\Gamma(\nu)}\int_a^tt^\rho(t^{\rho+1}-s^{\rho+1})^{\nu-2}s^{\rho}|\underline{f}(s)|ds \\
  %      &\le \frac{(\rho+1)^{2-\nu}(\nu-1)}{\Gamma(\nu)}M\int_a^tt^\rho(t^{\rho+1}-s^{\rho+1})^{\nu-2}s^{\rho}ds 
 %   \end{aligned}
%\end{equation*}
%Put $t^{\rho+1}-s^{\rho+1}=u$ then $s^\rho ds=-\frac{du}{\rho+1}$ and now the $\int u^{\nu-2}du=\frac{u^{\nu-1}}{\nu-1}.$ So, we get 
%\begin{equation*}
  %  \begin{aligned}
   %     |(_a^\rho\mathfrak{D}^\nu)' \underline{f}(t)|&\le  \frac{M(\rho+1)^{2-\nu}(\nu-1)}{\Gamma(\nu)} \frac{t^\rho(t^{\rho+1}-a
 %       ^{\rho+1})^{(\nu-1)}}{(\rho+1)(\nu-1)}\\
    %    &\le \frac{M(\rho+1)^{1-\nu}}{\Gamma(\nu)} b^\rho (b^{\rho+1}-a
    %    ^{\rho+1})^{(\nu-1)}
 %   \end{aligned}
%\end{equation*}
Then, by Leibniz rule of differentiation under integral, we have
\begin{equation*}
    \begin{aligned}
    \frac{\partial{I(x,y)}}{\partial{s}}&=\frac{\partial}{\partial s}\bigg(\int_a^{s}J(x,y)dx\bigg) \\&=\int_a^{s}\frac{\partial J(x,y)}{\partial s}dx+\frac{\partial s}{\partial s}J(s,y)-\frac{\partial a}{\partial s}J(a,y)\\&=\int_a^{s}\frac{\partial J(x,y)}{\partial s}dx
    \end{aligned}
\end{equation*}
as $J(s,y)=0$ and $\frac{\partial a}{\partial s}=0.$ Now, again using Leibniz rule of differentiation under integral,
\begin{equation*}
    \begin{aligned}
        \frac{\partial J(x,y)}{\partial s}&=\frac{\partial}{\partial s}\bigg(\int_c^{t}(s^{u+1}-x^{u+1})^{\gamma-1}(t^{v+1}-y^{v+1})^{\rho-1}x^uy^v\underline{f}(x,y)dy\bigg)\\&=(\gamma-1)(u+1)s^u\int_c^{t}(s^{u+1}-x^{u+1})^{\gamma-2}(t^{v+1}-y^{v+1})^{\rho-1}x^uy^v\underline{f}(x,y)dy.
    \end{aligned}
\end{equation*}
Therefore,
\begin{equation*}
    \begin{aligned}
        \frac{\partial{I(x,y)}}{\partial{s}}&= \int_a^{s}(\gamma-1)(u+1)s^u\bigg(\int_c^{t}(s^{u+1}-x^{u+1})^{\gamma-2}(t^{v+1}-y^{v+1})^{\rho-1}x^uy^v\underline{f}(x,y)dy\bigg)dx\\&=(\gamma-1)(u+1)s^u\int_a^{s}\int_c^{t}(s^{u+1}-x^{u+1})^{\gamma-2}(t^{v+1}-y^{v+1})^{\rho-1}x^uy^v\underline{f}(x,y)dydx.\\
        \bigg|\frac{\partial{I(x,y)}}{\partial{s}}\bigg|&=\bigg|(\gamma-1)(u+1)s^u\int_a^{s}\int_c^{t}(s^{u+1}-x^{u+1})^{\gamma-2}(t^{v+1}-y^{v+1})^{\rho-1}x^uy^v\underline{f}(x,y)dydx\bigg|\\&\le (\gamma-1)(u+1)s^u\int_a^{s}\int_c^{t}(s^{u+1}-x^{u+1})^{\gamma-2}(t^{v+1}-y^{v+1})^{\rho-1}x^uy^v|\underline{f}(x,y)|dydx\\&\le M(\gamma-1)(u+1)s^u\int_a^{s}\int_c^{t}(s^{u+1}-x^{u+1})^{\gamma-2}(t^{v+1}-y^{v+1})^{\rho-1}x^uy^vdydx\\&=M(\gamma-1)(u+1)s^u\int_a^{s}(s^{u+1}-x^{u+1})^{\gamma-2}x^udx\int_c^{t}(t^{v+1}-y^{v+1})^{\rho-1}y^vdy.
    \end{aligned}
\end{equation*}
Put $s^{u+1}-x^{u+1}=m$ and $t^{v+1}-x^{v+1}=n$. Then, $-(u+1)x^udx=dm$ and $-(v+1)y^vdy=dn$ and then further $\int m^{\gamma-2}dm=\frac{m^{\gamma-1}}{\gamma-1}$ and $\int n^{\rho-1}dn=\frac{n^\rho}{\rho}$. So, we get
\begin{equation*}
    \begin{aligned}
         \bigg|\frac{\partial{I(x,y)}}{\partial{s}}\bigg|&\le \frac{M(\gamma-1)(u+1)s^u}{(u+1)(v+1)(\gamma-1)\rho}(s^{u+1}-x^{u+1})^{\gamma-1}\bigg|_{x=a}^s(t^{v+1}-y^{v+1})^\rho\bigg|_{y=c}^t\\&=\frac{M(\gamma-1)(u+1)s^u}{(u+1)(v+1)(\gamma-1)\rho}(s^{u+1}-a^{u+1})^{\gamma-1}(t^{v+1}-c^{v+1})^\rho\\&\le \frac{M(\gamma-1)(u+1)b^u}{(u+1)(v+1)(\gamma-1)\rho}(b^{u+1}-a^{u+1})^{\gamma-1}(d^{v+1}-c^{v+1})^\rho
    \end{aligned}
\end{equation*}
as $(s,t)\in(a,b]\times(c,d].$
\\Hence,\[\frac{\partial}{\partial s} \bigg(_{(a,c)}^{(u,v)}\mathfrak{D}^{(\gamma,\rho)}\underline{f}(s,t)\bigg)\le \frac{M(u+1)^{1-\gamma}(v+1)^{-1}b^u(b^{u+1}-a^{u+1})^{\gamma-1}(d^{v+1}-c^{v+1})^\rho}{\Gamma(\gamma)\Gamma(\rho+1)}. \]
\\Thus, $\frac{\partial}{\partial s} \bigg(_{(a,c)}^{(u,v)}\mathfrak{D}^{(\gamma,\rho)}\underline{f}(s,t)\bigg)$ is bounded on $(a,b]\times(c,d].$ Also, as $ (s,t) \to (a ^+,c^+)$ can be continuously extended to $[a,b]\times[c,d],$ so partial derivative with respect to $s$ is bounded on $\Omega.$ \\Similarly, partial derivative with respect to $t$ is also bounded on $\Omega.$
So the $_{(a,c)}^{(u,v)}\mathfrak{D}^{(\gamma,\rho)}\underline{f}(s,t)$ is Lipschitz on $\Omega.$
\\ Similarly, we can show that $_{(a,c)}^{(u,v)}\mathfrak{D}^{(\gamma,\rho)}\overline{f}(s,t)$ is also Lipschitz on $\Omega.$ Hence, $\frac{\partial}{\partial s} \bigg(_{(a,c)}^{(u,v)}\mathfrak{D}^{(\gamma,\rho)}\underline{f}(s,t)\bigg)$ and  $\frac{\partial}{\partial s}\bigg(_{(a,c)}^{(u,v)}\mathfrak{D}^{(\gamma,\rho)}\overline{f}(s,t)\bigg)$ are the functions of bounded variation on $\Omega.$\\
        Next, we claim that for each $(s,t)\in \Omega$
    \begin{equation} \label{interval}
        \begin{aligned}  
     _{(a,c)}^{(u,v)}\mathfrak{D}^{(\gamma,\rho)} F(s,t)=\bigg[(_{(a,c)}^{(u,v)}\mathfrak{D}^{(\gamma,\rho)}) \underline{f}(s,t),(_{(a,c)}^{(u,v)}\mathfrak{D}^{(\gamma,\rho)})\overline{f}(s,t)\bigg]. 
       \end{aligned}
    \end{equation}  
        If $f$ is an integrable selection $F,$ then, we have 
        \[ \underline{f}(s,t)\le f(s,t) \le \overline{f}(s,t).\] for every $(s,t)\in \Omega.$
        Now, the term $\frac{(u+1)^{1-\gamma}(v+1)^{1-\rho}}{\Gamma(\gamma)\Gamma(\rho)}(s^{u+1}-x^{u+1})^{\gamma-1}(t^{v+1}-y^{v+1})x^uy^v$ is non negative for every $(x,y)\in [a,s]\times[c,t].$ So, integrating the above inequality gives 
        \begin{equation*}
        \begin{aligned}     
_{(a,c)}^{(u,v)}\mathfrak{D}^{(\gamma,\rho)} \underline{f}(s,t) \le _{(a,c)}^{(u,v)}\mathfrak{D}^{(\gamma,\rho)} f(s,t)\le  _{(a,c)}^{(u,v)}\mathfrak{D}^{(\gamma,\rho)} \overline{f}(s,t).
\end{aligned}
\end{equation*}
        From this, we can conclude that every element, $_{(a,c)}^{(u,v)}\mathfrak{D}^{(\gamma,\rho)} f(s,t)$ of $ _{(a,b)}^{(u,v)}\mathfrak{D}^{(\gamma,\rho)} F(s,t) $ belongs to the interval specified in (\ref{interval}). Now, since both $\underline{f}$ and $\overline{f}$ are the selections of $F.$ As a result, their corresponding fractional integral $(_{(a,b)}^{(u,v)}\mathfrak{D}^{(\gamma,\rho)} \underline{f})(s,t)$ and $(_{(a,b)}^{(u,v)}\mathfrak{D}^{(\gamma,\rho)} \overline{f})(s,t)$ belong to $_{(a,b)}^{(u,v)}\mathfrak{D}^{(\gamma,\rho)} F(s,t).$ Therefore, the interval in (\ref{interval}) is contained in the set $_{(a,b)}^{(u,v)}\mathfrak{D}^{(\gamma,\rho)} F(s,t).$ Combining the two inclusions yields equality in (\ref{interval}).\\
     Next, consider the partition
    \begin{equation*}
      \begin{aligned}
  \Gamma_s=\{0\le a=s_1 <s_2 <s_3<\ldots < s_N=b \}\\ \text{and} ~\Gamma_t=\{0\le c=t_1 <t_2 <t_3<\ldots < t_N=d \}
  \end{aligned}
  \end{equation*}
  \\of $\Omega=[a,b]\times[c,d].$ Then, for $i=1,2,3,\ldots, N,$ we have 
      \begin{equation*}
      \begin{aligned}
  &d_H(_{(a,c)}^{(u,v)}\mathfrak{D}^{(\gamma,\rho)}F(s_i,t_i),_{(a,c)}^{(u,v)}\mathfrak{D}^{(\gamma,\rho)}F(s_{i-1},t_{i-1}))\\=& d_H([_{(a,c)}^{(u,v)}\mathfrak{D}^{(\gamma,\rho)}\underline{f}(s_i,t_i),_{(a,c)}^{(u,v)}\mathfrak{D}^{(\gamma,\rho)}\overline{f}(s_i,t_i)],[_{(a,c)}^{(u,v)}\mathfrak{D}^{(\gamma,\rho)}\underline{f}(s_{i-1},t_{i-1}),_{(a,c)}^{(u,v)}\mathfrak{D}^{(\gamma,\rho)}\overline{f}(s_{i-1},t_{i-1})])\\
  =&\max \big\{ |_{(a,c)}^{(u,v)}\mathfrak{D}^{(\gamma,\rho)}\underline{f}(s_i,t_i)-_{(a,c)}^{(u,v)}\mathfrak{D}^{(\gamma,\rho)}\underline{f}(s_{i-1},t_{i-1})|, |_{(a,c)}^{(u,v)}\mathfrak{D}^{(\gamma,\rho)}\overline{f}(s_{i},t_i)-_{(a,c)}^{(u,v)}\mathfrak{D}^{(\gamma,\rho)}\overline{f}(s_{i-1},t_{i-1})|\big\}.
   \end{aligned}
  \end{equation*}
   Therefore,
   \begin{equation*}
   \begin{aligned}
   &\sum_{i=1}^N
d_H(_{(a,c)}^{(u,v)}\mathfrak{D}^{(\gamma,\rho)}F(s_i,t_i),_{(a,c)}^{(u,v)}\mathfrak{D}^{(\gamma,\rho)}F(s_{i-1},t_{i-1})) \\&\le \sum_{i=1}^N(|_{(a,c)}^{(u,v)}\mathfrak{D}^{(\gamma,\rho)} \underline{f}(s_i,t_i)-_{(a,b)}^{(u,v)}\mathfrak{D}^{(\gamma,\rho)} \underline{f}(s_{i-1},t_{i-1})|+|_{(a,c)}^{(u,v)}\mathfrak{D}^{(\gamma,\rho)} \overline{f}(s_i,t_i)-_{(a,b)}^{(u,v)}\mathfrak{D}^{(\gamma,\rho)}\overline{f}(s_{i-1},t_{i-1})|).
   \end{aligned}
   \end{equation*}
     \\ Evaluating the supremum over all the partitions $P$ of $\Omega=[a,b]\times[c,d]$, we get 
      \[ V_{(a,c)}^{(b,d)}(_{(a,c)}^{(u,v)}\mathfrak{D}^{(\gamma,\rho)}F) \le V_{(a,c)}^{(b,d)}(_{(a,c)}^{(u,v)}\mathfrak{D}^{(\gamma,\rho)} \underline{f}) +V_{(a,c)}^{(b,d)}(_{(a,c)}^{(u,v)}\mathfrak{D}^{(\gamma,\rho)} \overline{f})< \infty,\] 
      because both $_{(a,c)}^{(u,v)}\mathfrak{D}^{(\gamma,\rho)} \underline{f}$ and $_{(a,c)}^{(u,v)}\mathfrak{D}^{(\gamma,\rho)} \overline{f}$ are the functions of bounded variations in Arzela sense. As a result, the mapping  $_{(a,c)}^{(u,v)}\mathfrak{D}^{(\gamma,\rho)} F$ is of bounded variation on $\Omega$ with respect to the Hausdorff metric, $d_H$ in Arzela sense. 
 \end{proof}
 \begin{theorem} \label{lipschitz}
   Let $F:\Omega \rightrightarrows \mathbb{R} $ be a set-valued function possessing non-empty, compact, convex and Borel measurable values and integrable boundedness on $\Omega.$ If $F$ satisfies Lipschitz condition on $\Omega$ with respect to $d_H$ and $u,v \neq -1, ~~\gamma,\rho >1,$ then, for each $(s,t)\in \Omega,$ the set-valued mixed Katugampola integral $_{(a,c)}^{(u,v)}\mathfrak{D}^{(\gamma,\rho)} F(s,t)$ is also nonempty, compact and convex and the mapping to $_{(a,c)}^{(u,v)}\mathfrak{D}^{(\gamma,\rho)} F(s,t)$ retains Lipschitz continuity on $\Omega$ under Hausdorff metric, $d_H.$
     \end{theorem}
\begin{proof}
   In view of Theorem \ref{compact}, the set $_{(a,c)}^{(u,v)}\mathfrak{D}^{(\gamma,\rho)} F(s,t)$ is non-empty and compact for all $(s,t)\in \Omega$  . Our objective is to establish that $_{(a,c)}^{(u,v)}\mathfrak{D}^{(\gamma,\rho)} F(s,t)$ is  Lipschitz on $\Omega.$ Given that $F$ is Lipschitz on $\Omega$, let its Lipschitz constant be denoted by $L_F$. Therefore, 
   \[ d_H(F(s',t'),F(s'',t''))\le L_F |(s',t')-(s'',t'')| \text{ for all pairs of } (s',t'),(s'',t'') \in \Omega.\]  
Now, since $F(r,r')$ is compact for $(r,r')\in \Omega$, therefore bounded. So, we can define a bound as follows:  
\[ Q_{rr'}:= \sup \{|m| : m \in F(r,r')\} < \infty .\] 
Choose an arbitrary $(s,t)\in \Omega$ and $m \in F(s,t).$ Then, the definition of the Hausdorff distance guarantees the existence of some $ n \in F(r,r')$ for which
\[ |m-n|\le d_H(F(s,t),F(r,r')).\]
The Lipschitz continuity of $F$ gives 
\[ |m-n|\le d_H(F(s,t),F(r,r')) \le L_F|(s,t)-(r,r')|\le L_F|(b,d)-(a,c)|.\]
So,
\[|m-n|\le L_F|(b,d)-(a,c)|.\]
By triangle-inequality, we have
\[|m|\le |n|+|m-n|.\]
Meanwhile, $n\in F(r,r')$ implies that  $|n|\le Q_{rr'}$. So,
\[ |m| \le |n|+|m-n|\le Q_{rr'}+L_F((b,d)-(a,c)). \]
Let \[ R:= Q_{rr'}+L_F((b,d)-(a,c)).\]
So, it can be concluded that
\[ \sup \{|m|:m \in F(s,t)\}\le R \text{ for all } (s,t)\in \Omega.\]
Therefore, every integrable selection $f$ associated with $F$ obeys
\begin{equation} \label{f_bound}
    \begin{aligned}
 |f(s,t)| \le R  \text{ for all } (s,t) \in \Omega. 
  \end{aligned}
\end{equation}
 For each such selection, define the associated function, $I_f$ for $(s,t)\in \Omega$ as follows: 
 \[ I_f(s,t):= \frac{(u+1)^{1-\gamma}(v+1)^{1-\rho}}{\Gamma(\gamma)\Gamma(\rho)}\int_a^{s}\int_c^{t}(s^{u+1}-x^{u+1})^{\gamma-1}(t^{v+1}-y^{v+1})^{\rho-1}x^uy^vf(x,y)dydx .\]
 Since $u,v \neq -1,~~ \gamma,\rho >1$ and the selection, $f$ is bounded, we differentiate with respect to $s$ under the integral. Consequently, for each $(s,t) \in (a,b]\times(c,d],$ we obtain 
 \begin{equation*}
     \begin{aligned}
         \frac{\partial I_f(s,t)}{\partial s}=\frac{(u+1)^{2-\gamma}(v+1)^{1-\rho}(\gamma-1)s^u}{\Gamma(\gamma)\Gamma(\rho)}\int_a^{s}\int_c^{t}(s^{u+1}-x^{u+1})^{\gamma-2}(t^{v+1}-y^{v+1})^{\rho-1}x^uy^vf(x,y)dydx.
     \end{aligned}
 \end{equation*}

 The estimate in (\ref{f_bound}) yields that
 \begin{equation*}
     \begin{aligned}
         \bigg|\frac{\partial{I_f(s,t)}}{\partial s}\bigg| &\le R\frac{(u+1)^{2-\gamma}(v+1)^{1-\rho}(\gamma-1)s^u}{\Gamma(\gamma)\Gamma(\rho)}\int_a^{s}\int_c^{t}(s^{u+1}-x^{u+1})^{\gamma-2}(t^{v+1}-y^{v+1})^{\rho-1}x^uy^vdydx 
         \\&=R\frac{(u+1)^{2-\gamma}(v+1)^{1-\rho}(\gamma-1)s^u}{\Gamma(\gamma)\Gamma(\rho)}\int_a^{s}(s^{u+1}-x^{u+1})^{\gamma-2}x^udx\int_c^{t}(t^{v+1}-y^{v+1})^{\rho-1}y^vdy\\&=R\frac{(u+1)^{1-\gamma}(v+1)^{1-\rho}s^u}{\Gamma(\gamma)\Gamma(\rho)}(s^{u+1}-x^{u+1})^{\gamma-1}(t^{v+1}-b^{v+1})^{\rho}\\&\le R\frac{(u+1)^{1-\gamma}(v+1)^{1-\rho}b^u}{\Gamma(\gamma)\Gamma(\rho)}(c^{u+1}-a^{u+1})^{\gamma-1}(d^{v+1}-b^{v+1})^{\rho}  .  
         \end{aligned}
 \end{equation*}
 Accordingly, the function $I_f$ possesses Lipschitz continuity on $\Omega,$ with the associated Lipschitz constant $K$ expressed as follows::
 \[ K:=R\frac{(u+1)^{1-\gamma}(v+1)^{1-\rho}b^u}{\Gamma(\gamma)\Gamma(\rho)}(c^{u+1}-a^{u+1})^{\gamma-1}(d^{v+1}-b^{v+1})^{\rho}. \] 
 Since $K$ is independent of the choice of $f$, let $(s_i,t_j),(s_{i-1},t_{j-1})$ be arbitrary points in $\Omega$ and let $f$ be any integrable selection of $F.$ Then, as $I_f$ is Lipschitz continuous, we have
 \[ |I_f(s_i,t_j)-I_f(s_{i-1},t_{j-1})|\le K|(s_i,t_j)-(s_{i-1},t_{j-1})|.\] 
 For any $m'\in _{(a,c)}^{(u,v)}\mathfrak{D}^{(\gamma,\rho)} F(s_i,t_j),$ there exist a selection $f$ for which $m=I_f(s_i,t_j).$ Now choose $n'\in _{(a,c)}^{(u,v)}\mathfrak{D}^{(\gamma,\rho)} F(s_{i-1},t_{j-1})$  for which $n=I_f(s_{i-1},t_{j-1})$. Then it follows that:
 \[ |m'-n'| \le K|(s_i,t_j)-(s_{i-1},t_{j-1})|.\]
 Evaluating the infimum over all $n'\in _{(a,c)}^{(u,v)}\mathfrak{D}^{(\gamma,\rho)} F(s_{i-1},t_{j-1})$ followed by taking the supremum over $m'\in _{(a,c)}^{(u,v)}\mathfrak{D}^{(\gamma,\rho)} F(s_i,t_j)$ we get, 
 \begin{equation} \label{equation3}
   \sup_{m'\in _{(a,c)}^{(u,v)}\mathfrak{D}^{(\gamma,\rho)} F(s_i,t_j)} \inf_{n'\in _{(a,c)}^{(u,v)}\mathfrak{D}^{(\gamma,\rho)} F(s_{i-1},t_{j-1})} |m-n| \le K|(s_i,t_j)-(s_{i-1},t_{j-1})|. 
   \end{equation}
 Repeating the same argument when $(s_i,t_j)$ and $(s_{i-1},t_{j-1})$ are interchanged, we get, 
 \begin{equation} \label{equation4}
  \sup_{n'\in _{(a,c)}^{(u,v)}\mathfrak{D}^{(\gamma,\rho)} F(s_{i-1},t_{j-1})} \inf_{m'\in _{(a,c)}^{(u,v)}\mathfrak{D}^{(\gamma,\rho)} F(s_i,t_j)} |m-n| \le K|(s_i,t_i)-(s_{i-1},t_{j-1})|. 
  \end{equation}
By combining the inequalities in (\ref{equation3}) and (\ref{equation4}) and making use of the Hausdorff metric definition, it follows that
 \[ d_H(_{(a,c)}^{(u,v)}\mathfrak{D}^{(\gamma,\rho)} F(s_i,t_j),_{(a,c)}^{(u,v)}\mathfrak{D}^{(\gamma,\rho)} F(s_{i-1},t_{j-1}))\le K|(s_i,t_j)-(s_{i-1},t_{j-1})|.\]
 Consequently, the mapping $_{(a,c)}^{(u,v)}\mathfrak{D}^{(\gamma,\rho)} F(s,t)$ is Lipschitz continuous on $\Omega$ which completes the proof.
\end{proof} 
 
\section{Existence of Continuous and Lipschitz Selection} \label{sec5}

\begin{theorem}\cite[Theorem 9.1.2]{Aubin2} \label{cts} (Existence of Continuous Selection) Let $F$ be a lower semicontinuous set-valued map with closed convex values from a compact metric space $X$ to a Banach space $Y.$ It does have a continuous selection.
\end{theorem}

\begin{theorem} \label{ctskatu}
 Let $F:\Omega \rightrightarrows \mathbb{R}$ be a set-valued mapping with non empty, compact and convex values. Suppose $F$ is Borel measurable and integrably bounded on $\Omega$ and we represent the set-valued mixed Katugampola integral by $_{(a,c)}^{(u,v)}\mathfrak{D}^{(\gamma,\rho)} F(s,t)$, where $u,v \neq -1, \gamma,\rho >1.$ Then the mapping  $_{(a,b)}^{(u,v)}\mathfrak{D}^{(\gamma,\rho)} F(s,t)$ admits a continuous selection. 
\end{theorem}
\begin{proof}
  Assume that $ u,v \neq -1, ~~\gamma,\rho>1$ and let $F:\Omega \rightrightarrows \mathbb{R}$ be a Borel measurable, integrably bounded set-valued mapping with non-empty, compact and convex values. For every $(s,t)\in \Omega,$ set  $K(s,t) := _{(a,b)}^{(u,v)}\mathfrak{D}^{(\gamma,\rho)} F(s,t).$
  Now, Theorem \ref{bounded} implies that the set-valued mixed Katugampola fractional integral, $K(s,t)$ is non-empty at every point of $\Omega,$ and Theorem \ref{convex} shows that $K(s,t)$ is convex. Additionally, we get the compactness of $K(s,t)$ from Theorem \ref{compact}. Furthermore, by Theorems \ref{continuity}, $K$ is continuous with respect to $d_H.$
  Consequently, the conditions of continuous selection result stated in Theorem \ref{cts}  are met. It follows that a selection,
  $ k:\Omega \to \mathbb{R}\text{ satisfying } k(s,t) \in K(s,t)= _{(a,c)}^{(u,v)}\mathfrak{D}^{(\gamma,\rho)} F(s,t) \text{ for every } (s,t) \in \Omega$ can be obtained which is continuous with respect to $d_H$ .

  Consequently, the set-valued mixed Katugampola fractional integral mapping popssesses a continuous selection. 
  \end{proof}
  \begin{theorem}(Existence of Lipschitz Selection) \label{lip} \cite[Theorem 9.4.3]{Aubin2}
     Consider a metric space $X$. Let $F:X\rightrightarrows \mathbb{R}^n$ be a Lipschitz set-valued map which assumes non-empty, closed and convex values. Then $F$ admits a Lipschitz selection $f.$ 
  \end{theorem}
  
\begin{theorem}
    For a set-valued mapping $F$, satisfying the assumptions of Theorem \ref{ctskatu}, Lipschitz continuity of $F$ on $\Omega$ with respect to  $d_H$ ensures the existence of a Lipschitz selection of $_{(a,b)}^{(u,v)}\mathfrak{D}^{(\gamma,\rho)} F(s,t)$.
\end{theorem}
\begin{proof}
    Under the framework of Theorem \ref{ctskatu}, assume further that the set-valued mapping, $F$ admits Lipschitz continuity on $\Omega$ with respect to Hausdorff metric $d_H.$ Then, by Theorem \ref{lipschitz}, $K$ is also Lipschitz continuous. Hence, $K$ satisfies the requirements of Theorem \ref{lip}, and consequently, admits a Lipschitz selection
    $ k:\Omega \to \mathbb{R} \text{ such that } k(s,t) \in K(s,t)= _{(a,c)}^{(u,v)}\mathfrak{D}^{(\gamma,\rho)} F(s,t) \text{ for every } (s,t) \in \Omega. $
Therefore, the set-valued mixed Katugampola fractional integral mapping possesses a Lipschitz selection on $\Omega$, and the result follows.
\end{proof}
\begin{theorem}
  Consider a set-valued function $F:\Omega \rightrightarrows \mathbb{R}$ with non-empty, compact and convex values and parameters $u,v \neq -1, \gamma,\rho > 0.$ Define $K(s,t)= _{(a,c)}^{(u,v)}\mathfrak{D}^{(\gamma,\rho)} F(s,t) \text{~~for~~ every~~} (s,t)\in \Omega.$ According to Theorem \ref{bounded}, each $K(s,t)$ is a non-empty and compact subset of $\mathbb{R}.$ Hence, it's extremal selections can be defined as follows:  
  \[k_+(s,t):=\sup K(s,t) \text{ and }  k_-(s,t):=\inf K(s,t).\]
  
  Assume that $F$ is Borel measurable and integrably bounded on $\Omega$ with non-empty, compact values. Then we have the following results: 
  \begin{enumerate}[label=(\alph*)]
      \item For $ u,v \neq -1 \text{ and } \gamma,\rho > 0,$ the mapping $K$ is continuous on $\Omega$ with $k_+$ and $k_-$ serving as continuous selections of $K$.
     
      \item Suppose that $F$ takes convex values and is Lipschitz on $\Omega$ and $ p,q \neq -1, \gamma,\rho > 1,$ then $K$ is also Lipschitz on $\Omega$ and its extreme selections $k_+$ and $k_-$ are Lipschitz on $\Omega$ with their Lipschitz constants bounded above by that of $K.$ 
  \end{enumerate}
\end{theorem}
\begin{proof}
    Theorem \ref{bounded} guarantees that $K(s,t)=_{(a,c)}^{(u,v)}\mathfrak{D}^{(\gamma,\rho)} F(s,t) \text{ is non-empty and compact in } \mathbb{R}\\ \text{ for all } (s,t)\in \Omega$. Thus, the infimum and supremum of $K(s,t)$ are attained for each $(s,t) \in \Omega.$ So, the selections $k_-$ and $k_+$ are well defined.  
    \begin{enumerate}[label=(\alph*)]
        \item By definition of Hausdorff metric, 
        \[ |k_+(s,t)-k_+(s',t')| \le d_H(K(s,t),K(s',t')) \text{ for all } (s,t),(s',t') \in \Omega\]
        and similarly, 
        \[ |k_-(s,t)-k_-(s',t')| \le d_H(K(s,t),K(s',t')) \text{ for all } (s,t),(s',t') \in \Omega .\]
        The continuity of $K$ therefore, implies the continuity of its selections, $k_+$ and $k_-$. 
    
         \item Suppose that the conditions of Theorem \ref{ctskatu} hold. Then $K$ is Lipschitz on $\Omega$ and let $L$ denote its Lipschitz constant. So, for arbitrary $(s,t) \text{and} (s',t') \in \Omega,$ we have 
         \[ |k_+(s,t)-k_+(s',t')| \le d_H(K(s,t),K(s',t')) \le L|(s,t)-(s',t')|.\]
         Similarly, \[ |k_-(s,t)-k_-(s',t')| \le d_H(K(s,t),K(s',t')) \le L|(s,t)-(s',t')|\] for all $(s,t), (s',t')\in \Omega.$ Therefore, $k_+$ and $k_-$ are Lipschitz on $\Omega.$ Moreover, 
         Lipschitz constant of both $k_+$ and $k_-$ are bounded by that of $K.$ 
    \end{enumerate}
\end{proof}
\section{Future Scope}
For future research, the fractal dimension of set-valued mixed Katugampola integral corresponding to a bivariate function can be explored. Also, one can investigate the existence of selections of set-valued mixed Katugampola integral, which possess a bounded variation.
\section*{Declaration}
\noindent
\textbf{Conflicts of interest.} The authors declare no conflict of interest.\\
\\
\noindent
\textbf{Data availability:} Not applicable.\\
\\
\noindent 
\textbf{Code availability:} Not applicable.\\
\\
\noindent
\textbf{Authors' contributions:} Each author contributed equally to this manuscript.

\section*{Acknowledgements}
 The first author is grateful to Punjab Engineering College, Chandigarh  for providing financial support through the institute fellowship.

\bibliographystyle{amsalpha}

\end{document}